\documentclass[12pt]{article}
\usepackage[top=1in, bottom=1in, left=1in, right=1in]{geometry}
\usepackage{graphicx, amsfonts,amssymb,amsthm,amsbsy,latexsym,amscd,amsmath,dsfont,euscript,enumerate,manfnt, marvosym,verbatim, calc,mathrsfs,marvosym,textcomp, color,xcolor,tikz-cd,setspace,stmaryrd,upgreek,bm} 
\usepackage{mathtools}
\usepackage{pgf,tikz,amsmath}
\usepackage{blkarray}
\usepackage{caption}
\usepackage{enumerate}
\usepackage[pagebackref,colorlinks=true,
linkcolor=blue,
urlcolor=red,colorlinks,
citecolor=green]{hyperref}
\usepackage{cleveref}
\usepackage{parskip}
\usepackage{setspace}
\makeatletter
\def\thm@space@setup{%
  \thm@preskip=10pt 
  \thm@postskip=6pt 
}
\makeatother

\usepackage{refcount}

\newtheorem*{theorem*}{Theorem}

\newtheorem*{eventown}{Eventown theorem}

\crefname{lemma}{Lemma}{Lemmas}
\crefname{corollary}{Corollary}{Corollaries}

\Crefname{lemma}{Lemma}{Lemmas}
\Crefname{corollary}{Corollary}{Corollaries}

\crefalias{corollary}{corollary}

\crefname{claim}{claim}{claims}
\Crefname{claim}{Claim}{Claims}

\crefname{subclaim}{subclaim}{subclaims}
\Crefname{subclaim}{Subclaim}{Subclaims}

\theoremstyle{definition}

\newtheorem*{acknowledgement}{Acknowledgement}

\usepackage[T1]{fontenc}
\usepackage{lmodern}
\title{A Short Combinatorial Proof of the Eventown Theorem}
\author{
    Abisek Dewan\thanks{\text{ad22rs069@iiserkol.ac.in}}  \\[0.2em]
    \small Department of Mathematics and Statistics, IISER Kolkata, India
}

\date{}

\begin{document}

\maketitle
\begin{abstract}
The Eventown theorem states that if every member of a family of subsets of an \(n\)-element set has even cardinality and any two distinct members intersect in an even number of elements, then the family has at most $2^{\lfloor n/2\rfloor}$ members. The original proof of the theorem, published by Berlekamp in 1969, used linear algebraic methods. In this note, we give a short and direct combinatorial proof of the Eventown theorem without using any tools from linear algebra.
\end{abstract}

\noindent {\bf Key words:} Eventown Theorem; Extremal set theory.

\noindent {\bf AMS Subject Classification:}  05D05.

\section{Introduction}

A family $\mathcal{A}$ of subsets of $[n]=\{1,2,...,n\}$ is said to be an \emph{Eventown} (resp. \emph{Oddtown}) family if the size of each member of $\mathcal{A}$ is even (resp. odd) and  if $|A \cap B|$ is even for distinct $A,B\in\mathcal{A}$. Answering a question posed by Erdős on the maximum size of such a family $\mathcal{A}$, Berlekamp \cite{berlekamp1969subsets} and Graver \cite{graver1975boolean} independently proved that $|\mathcal{A}| \le 2^{\lfloor n/2\rfloor}$. To see that the bound is attained, choose $\lfloor n/2\rfloor$ disjoint pairs in $[n]$ and take all possible unions of these pairs to get an Eventown family with exactly $2^{\lfloor n/2\rfloor}$ members. Berlekamp and Graver used linear algebra over $\mathbb{F}_2$ to prove the upper bound. They represented each member of an Eventown family $\mathcal{A}$ by its characteristic vector. Since intersection of any two members of $\mathcal{A}$ has even size, the dot product of any two of these vectors is zero over $\mathbb{F}_2$. This implies that the dimension of the subspace spanned by characteristic vectors of $\mathcal{A}$ is at most $\lfloor n/2\rfloor$, so the family $\mathcal{A}$ has at most $2^{\lfloor n/2\rfloor}$ members. In the same paper \cite{berlekamp1969subsets} Berlekamp also proves that the maximum size of an Oddtown family of $[n]$ is $n$, which is called the Oddtown theorem. The proof of this results can also be found in the monograph \cite{babai1992linear} of Babai and Frankl. Both of the proofs uses linear algebraic methods.

In 2022, Calum Buchanan in his teaching notes \cite{buchanan} presents Fedor Petrov’s counting proof \cite{petrov} of the Oddtown theorem and asks for a combinatorial proof of the Eventown theorem. A proof of the Eventown theorem can also be deduced from Sgall’s result on restricted intersections~\cite[Corollary~3.5]{sgall1999bounds}. Here we give a short and direct combinatorial proof of the Eventown theorem which does not use any linear algebraic arguments. Our proof is motivated by Lemma 2.1 of Banerjee and Dewan \cite{banerjee2026eventown}, which shows that every self-orthogonal binary subspace has two disjoint coordinate sets, either of which determines every vector in the subspace. Here we work directly with the original set family.

\section{Proof of the Eventown theorem}
For $A,S\subseteq[n]$, the \emph{trace}
of $A$ on $S$ is $A\cap S$. We say that $S$ \emph{distinguishes} a
family $\mathcal F$ of subsets of $[n]$ if distinct members of
$\mathcal F$ have distinct traces on $S$. Such an $S$ is
\emph{inclusion-minimal} if no proper subset of $S$ distinguishes
$\mathcal F$. For $A,B\subseteq[n]$, their \emph{symmetric difference}
is $A\triangle B=(A\setminus B)\cup(B\setminus A)$.

\begin{eventown}
Let $\mathcal F$ be a family of subsets of $[n]$ such
that $|A\cap B|$ is even for all $A,B\in\mathcal F$, including $A=B$.
Then $|\mathcal F|\le 2^{\lfloor n/2\rfloor}$, and this bound is sharp.
\end{eventown}

\begin{proof}
Since $[n]$ distinguishes $\mathcal F$, we may choose an
inclusion-minimal set $S\subseteq[n]$ that distinguishes $\mathcal F$.
We claim that $T=[n]\setminus S$ also distinguishes $\mathcal F$.

Suppose, for the sake of contradiction, that $T$ fails to distinguish $\mathcal F$. Then there exist distinct $A,B\in\mathcal F$ such that $A\cap T=B\cap T$.
Thus $D=A\triangle B$ is a nonempty subset of $S$. For every
$C\in\mathcal F$, we have
\[
  |C\cap D| = |C\cap A|+|C\cap B|-2|C\cap A \cap B| \equiv 0 \pmod{2}.
\]
Consider an element $x\in D$. We show that $S\setminus\{x\}$ still distinguishes
$\mathcal F$. Suppose $C,C'\in\mathcal F$ have the same trace on
$S\setminus\{x\}$. They then agree on $D\setminus\{x\}$. If exactly
one of them contained $x$, the numbers $|C\cap D|$ and $|C'\cap D|$
would differ by one, which is not possible since both are even. Hence $C$ and $C'$ agree
at $x$ as well. They therefore have the same trace on $S$, so $C=C'$.
This proves that $S\setminus\{x\}$ distinguishes $\mathcal F$,
contradicting the inclusion-minimality of $S$. Therefore the claim follows.

Since both $S$ and $T=[n]\setminus S$ distinguishes $\mathcal F$,
counting traces on the smaller of the two parts gives
\[
  |\mathcal F|
  \le 2^{\min\{|S|,\,n-|S|\}}
  \le 2^{\lfloor n/2\rfloor}.
\]
The construction given in the introduction shows that this bound is sharp. 

\end{proof}

\begin{acknowledgement}
  The work of the author Abisek Dewan is supported by University Grants Commission, India (Beneficiary Code/Flag: BWBDA00147662 U). The author thanks Rajiv Mishra for helpful discussions.

\end{acknowledgement}

 \bibliographystyle{siam}
 	\bibliography{evenbib}
    \nocite{*}

\end{document}